\documentclass[12pt,a4paper]{article}
\usepackage[T1]{fontenc}
\usepackage{amsmath,amssymb,amsthm}
\usepackage{geometry}
\usepackage{hyperref}
\usepackage{tikz}
\usetikzlibrary{arrows.meta,positioning,fit,backgrounds}
\newtheorem{theorem}{Theorem}
\newtheorem{lemma}[theorem]{Lemma}
\newtheorem{proposition}[theorem]{Proposition}
\newtheorem{corollary}[theorem]{Corollary}
\theoremstyle{definition}
\newtheorem{example}[theorem]{Example}
\newtheorem{problem}[theorem]{Problem}
\theoremstyle{remark}

\newtheorem*{remark*}{Remark}
\title{Spreads of degrees in maximal $d$-degenerate graphs}
\author{%
  Yair Caro\\
  {\small University of Haifa-Oranim, Kiryat Tiv'on, Israel}\\[0.65em]
    Christina Zarb\thanks{Christina Zarb is the corresponding author
    (\href{mailto:christina.zarb@um.edu.mt}{\nolinkurl{christina.zarb@um.edu.mt}}).}\\
  {\small Department of Mathematics, University of Malta, Malta}%
}
\date{}
\begin{document}
\maketitle
\begin{abstract}
For a graph $G$ and an integer $k \ge 0$, let $\operatorname{sp}(G,k)$ be the largest cardinality of a set of vertices whose degrees differ by at most $k$. We determine the exact value of
\[
\operatorname{MD}(n,d,k) = \min\{\operatorname{sp}(G,k) : G \text{ is a maximal } d\text{-degenerate graph of order } n\}
\]
for every pair $(d,k)$ and all $n \ge d+1$, including all orders below the uniform threshold. In particular, for $h = k+1$ and $t = \max\{1, \lceil 2d/h \rceil\}$, we establish the uniform threshold $n \ge d + th + 1$ from which $\operatorname{MD}(n,d,k)$ coincides with the general degree-sequence lower bound, yielding
\[
\lim_{n\to\infty} \frac{\operatorname{MD}(n,d,k)}{n} = \frac{2(th-d)}{ht(t+1)}.
\]
We give explicit constructions of asymptotically extremal graphs and show that the degree sequence of an extremal graph differs from the packed sequence in at most a bounded number of entries for each fixed $(d,k)$. We also compare the minima over $d$-trees and maximal outerplanar graphs. For $k\ge d-1$, the minimum over $d$-trees is at most $2d$ above the maximal $d$-degenerate minimum. The two classes also have the same asymptotic minimum for all $k$ when $d\le4$. We determine exactly when the two minima differ for $d=2$, and obtain a linear gap between the $2$-tree and maximal outerplanar minima for $k\ge4$.
\end{abstract}

\section{Introduction}\label{sec:introduction}

All graphs are finite, simple, and undirected. For a graph $G$ and a nonempty set $B\subseteq V(G)$, the \emph{spread} of $B$ is
\[
\operatorname{sp}(B)=\max_{v\in B}\deg(v)-\min_{v\in B}\deg(v).
\]
For an integer $k\ge 0$, the \emph{$k$-spread number} of $G$ is
\[
\operatorname{sp}(G,k)=\max\{|B|:\varnothing\ne B\subseteq V(G),\ \operatorname{sp}(B)\le k\}.
\]
Thus $\operatorname{sp}(G,0)=\operatorname{rep}(G)$, the repetition number introduced by Caro and West~\cite{CW09}. If $n_j$ denotes the number of vertices of degree $j$, then
\begin{equation}\label{eq:window}
\operatorname{sp}(G,k)=\max_{p\ge 0}(n_p+n_{p+1}+\cdots+n_{p+k}),
\end{equation}
so this parameter depends only on the degree sequence. In other words, it is the largest number of degrees that can be captured by a window of $k+1$ consecutive integers.

A graph is \emph{$d$-degenerate} if every nonempty subgraph contains a vertex of degree at most $d$; it is \emph{maximal $d$-degenerate} if no edge can be added while preserving $d$-degeneracy. For $d=1$ these graphs are trees, while for $d=2$ they include both $2$-trees and maximal outerplanar graphs. A maximal $d$-degenerate graph of order $n\ge d+1$ has minimum degree $d$ and exactly
\[
m=dn-\binom{d+1}{2}
\]
edges. We study the minimum possible $k$-spread number in this class:
\[
\operatorname{MD}(n,d,k)=
\min\{\operatorname{sp}(G,k):G\text{ is maximal $d$-degenerate of order }n\}.
\]

Throughout, $d\ge1$, $k\ge0$, and $n\ge d+1$ unless otherwise specified. Put
\[
h=k+1,\qquad
t=\max\left\{1,\left\lceil\frac{2d}{h}\right\rceil\right\},
\qquad N=n-d-1,
\]
and retain $m=dn-\binom{d+1}{2}$. In the notation of~\cite{CSZ26a}, for an integer $s\ge1$ put
\[
P(n,s)=(p_1,\dots,p_n),\qquad
p_i=d+h\left\lfloor\frac{i-1}{s}\right\rfloor,\qquad
\Sigma(n,s)=\sum_{i=1}^{n}p_i.
\]
Let $s^*(n)=\min\{s\ge1:\Sigma(n,s)\le2m\}$.

For every integer $\tau \geq 1$, define
\[
f_{\tau}=f_{\tau}(n,d,k):=
\frac{2n(\tau h-d)+2d(d+1)}
{h\tau(\tau+1)},
\]
and put
\[
x_n=\frac{dN}{nh},
\qquad
t_n=\max\{1,\lceil 2x_n\rceil\}.
\]
The following theorem states the principal exact and asymptotic conclusions.

\begin{theorem}[Main exact and asymptotic result]\label{thm:intro_main}
For all integers $d\ge1$, $k\ge0$ and $n\ge d+1$,
\[
\operatorname{MD}(n,d,k)\ge s^*(n).
\]
Moreover:
\begin{enumerate}
\item If $n\ge d+th+1$, then
\[
\operatorname{MD}(n,d,k)=s^*(n)=\lceil f_{t_n}\rceil.
\]
If, in addition, $2x_n\ge t-1$, then $t$ is a maximizing index and
\[
\operatorname{MD}(n,d,k)=s^*(n)
=\left\lceil\frac{2n(th-d)+2d(d+1)}{ht(t+1)}\right\rceil.
\]
\item Consequently,
\[
\lim_{n\to\infty}\frac{\operatorname{MD}(n,d,k)}{n}
=\frac{2(th-d)}{ht(t+1)}.
\]
\item Theorem~\ref{thm:all_n} gives an exact formula for every order $n\ge d+1$, including the finite range below the threshold where the lower bound need not be attained.
\end{enumerate}
\end{theorem}

The theorem gives a uniform range in which the general lower bound is always attained. Below that range, the degree window may contain every vertex simply because all degrees lie in an interval of at most $k+1$ possible values, and there can also be genuine small-order exceptions to the simpler expression $\max\{s^*(n),s_b(n)\}$; for example, $(n,d,k)=(15,8,2)$ has $s^*(n)=s_b(n)=5$ but $\operatorname{MD}(15,8,2)=6$. The exact finite-order formula in Theorem~\ref{thm:all_n} records precisely the additional upper-capacity constraint responsible for such cases.

We next show that the asymptotic value is not merely a consequence of a numerical degree-sequence bound: it is achieved by explicit graphs. Our construction has a core formed by the $d$th power of a path, together with several degree classes arranged in levels. The core supplies the vertices whose degrees are already at least $2d$, while the new levels are attached in a prescribed order so that every new vertex has exactly $d$ earlier neighbours. This makes maximal $d$-degeneracy automatic, while a bipartite degree-allocation argument realizes the desired degree classes.

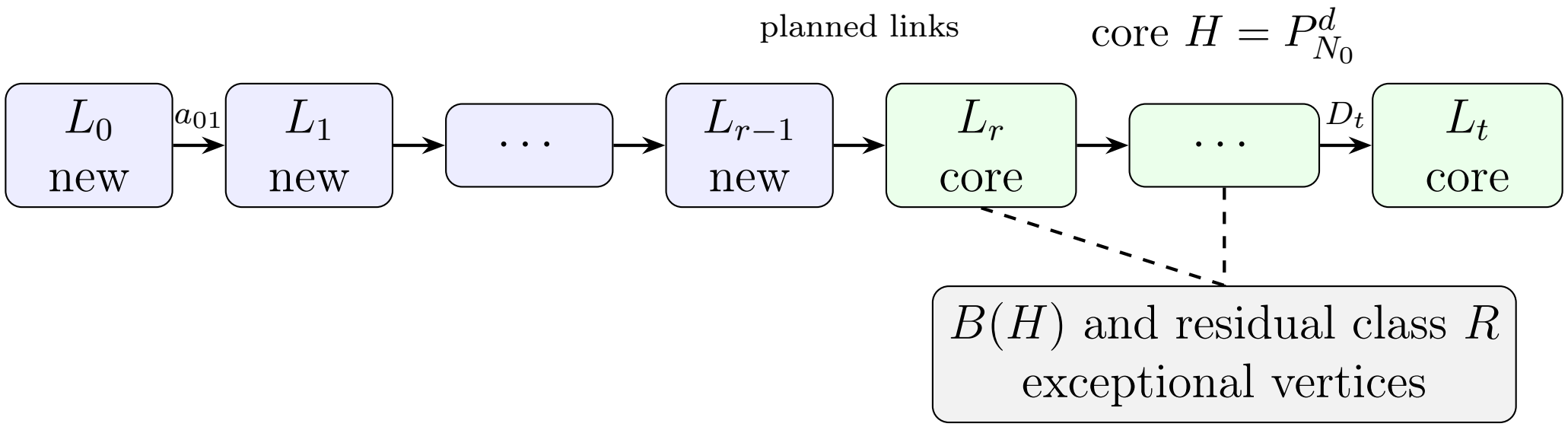
\begin{figure}[ht]
\centering
\begin{tikzpicture}[
  level/.style={draw,rounded corners,minimum width=1.45cm,minimum height=0.72cm,align=center,fill=blue!7},
  core/.style={draw,rounded corners,minimum width=1.65cm,minimum height=0.72cm,align=center,fill=green!8},
  arr/.style={-{Stealth[length=2mm]},thick},
  node distance=0.55cm and 0.45cm
]
\node[level] (l0) {$L_0$\\new};
\node[level,right=of l0] (l1) {$L_1$\\new};
\node[level,right=of l1] (dots) {$\cdots$};
\node[level,right=of dots] (lrm) {$L_{r-1}$\\new};
\node[core,right=of lrm] (lr0) {$L_r$\\core};
\node[core,right=of lr0] (ltm) {$\cdots$};
\node[core,right=of ltm] (lt) {$L_t$\\core};
\node[draw,rounded corners,below=0.85cm of ltm,minimum width=3.7cm,minimum height=0.72cm,fill=gray!10,align=center] (boundary) {$B(H)$ and residual class $R$\\exceptional vertices};
\draw[arr] (l0) -- node[above,font=\scriptsize] {$a_{01}$} (l1);
\draw[arr] (l1) -- (dots);
\draw[arr] (dots) -- (lrm);
\draw[arr] (lrm) -- node[above=24pt,font=\scriptsize,fill=white,inner sep=1pt] {planned links} (lr0);
\draw[arr] (lr0) -- (ltm);
\draw[arr] (ltm) -- node[above,font=\scriptsize] {$D_t$} (lt);
\draw[dashed,thick] (lr0.south) -- (boundary.north);
\draw[dashed,thick] (ltm.south) -- (boundary.north);
\node[above=0.2cm of ltm,font=\small] {core $H=P_{N_0}^d$};
\end{tikzpicture}
\caption{Schematic of the layered construction. New levels are added in reverse order, each vertex receiving exactly $d$ back-neighbours. The core levels supply the prescribed forward-degree demands; boundary and residual vertices form a bounded exceptional set. The arrows indicate degree allocations, not necessarily complete bipartite graphs.}
\label{fig:layered}
\end{figure}

Theorem~\ref{thm:uniform} and Example~\ref{ex:special_cases} give explicit constructions with $k$-spread within a bounded additive error of the lower bound. We also characterize the extremal degree sequences and bound their total deviation from the packed sequence.

For a $d$-tree, each added vertex is joined to a $d$-clique. We show that its minimum $k$-spread differs from the maximal $d$-degenerate minimum by at most $2d$ whenever $k\ge d-1$, and that the asymptotic minima agree for all $k$ when $d\le4$. For $d=2$ we determine the finite-order difference between the two minima. The maximal outerplanar minimum has the same asymptotic coefficient for $k\le3$ and a strictly larger coefficient for $k\ge4$.

Section~\ref{sec:preliminaries} collects the degree-spread and graph-structural results used throughout. Section~\ref{sec:exact} determines $\operatorname{MD}(n,d,k)$ for every order and establishes the uniform threshold. Section~\ref{sec:constructions} gives explicit constructions and characterizes extremal degree sequences. Section~\ref{sec:dtrees} compares the three graph classes. Section~\ref{sec:concluding} establishes existence of the $d$-tree limit and states the remaining problem.

\section[Preliminaries, established results and initial bounds]{\raggedright Preliminaries, established results and initial bounds}\label{sec:preliminaries}

\subsection{Degree-spread results from earlier papers}\label{sec:earlier_spread}
For a nondecreasing integer sequence $D=(d_1,\dots,d_n)$ with $d_1=d$, write $\operatorname{sp}(D,k)$ for the maximum number of terms in an interval of $h$ consecutive integers, as in~\eqref{eq:window}. We use the notation of Section~\ref{sec:introduction} and write $u^+=\max\{u,0\}$.

The following packed-sequence criterion is Lemma~6 of Caro, \v{S}krekovski, and Zarb~\cite{CSZ26a}.
\begin{lemma}[{\cite[Lemma 6]{CSZ26a}}]\label{lem:packed}
Let $D$ be nondecreasing with $d_1 = d$ and let $s \ge 1$. Then $\operatorname{sp}(D,k) \le s$ if and only if $d_{i+s} \ge d_i + h$ for all $1 \le i \le n-s$. In that case $d_i \ge p_i$ for every $i$, and hence
\[
\sum_{i=1}^n d_i \ge \Sigma(n,s).
\]
\end{lemma}
The following optimization formula is a specialization of results in~\cite[Theorems~2 and~8 and Lemma~3]{CSZ26a}. We include a proof to record the exact cutoff for the fixed index $t$.
\begin{lemma}[Packed lower-bound optimization]\label{lem:packed_optimization}
For every $n\ge d+1$,
\[
s^*(n)=\max_{\tau\ge1}\lceil f_\tau\rceil=\lceil f_{t_n}\rceil.
\]
If $t=1$, then $t_n=t$ for every $n$. If $t\ge2$, then
\[
t_n=t \quad\Longleftrightarrow\quad
n>\frac{2d(d+1)}{2d-(t-1)h}.
\]
At equality in the cutoff, $t$ and $t-1$ both maximize $f_\tau$. Thus $\lceil f_t\rceil=s^*(n)$ whenever $2x_n\ge t-1$.
\end{lemma}
\begin{proof}
Counting the packed increments by levels gives
\begin{equation}\label{eq:packed_sum}
\Sigma(n,s)-nd=h\sum_{j\ge1}(n-js)^+
=h\max_{\tau\ge0}\left(\tau n-\binom{\tau+1}{2}s\right).
\end{equation}
Since $2m-nd=dN$, the condition $\Sigma(n,s)\le2m$ is equivalent to $s\ge f_\tau$ for every $\tau\ge1$. Also
\[
f_{\tau+1}-f_\tau=\frac{2n(2x_n-\tau)}{\tau(\tau+1)(\tau+2)},
\]
so $t_n$ maximizes $f_\tau$. If $2x_n$ is a positive integer, the two maximizing indices are $t_n$ and $t_n+1$. Since $0\le 2x_n<2d/h\le t$, for $t\ge2$ the equality $t_n=t$ is equivalent to $2x_n>t-1$. Substituting $2x_n=2d(n-d-1)/(nh)$ gives the stated cutoff, with a tie when $2x_n=t-1$.
\end{proof}

We shall also use the equality characterization supplied by Lemma~7 and Proposition~5(ii) of~\cite{CSZ26a}.
\begin{lemma}[Equality in the packed degree-sum bound]\label{lem:packed_equality}
Let $G$ be a maximal $d$-degenerate graph of order $n$, and suppose that equality holds in the degree-spread lower bound of~\cite[Theorem~2]{CSZ26a} for an index $\tau\ge1$, with corresponding value $s=f_\tau$ an integer. Then every degree of $G$ belongs to
\[
\{d,d+h,\dots,d+\tau h\},
\]
and, writing $n_j$ for the number of vertices of degree $j$, one has
\[
n_{d+ih}=s\quad(0\le i<\tau),\qquad n_{d+\tau h}=n-\tau s\le s.
\]
In particular, if $E:=2m-\Sigma(n,s)=0$, the packed sequence $P(n,s)$ is the only possible degree sequence attaining the bound.
\end{lemma}

Let $\operatorname{MOP}(n,k)$ be the minimum of $\operatorname{sp}(G,k)$
over all maximal outerplanar graphs of order $n\ge3$. Theorem~3.2 of
Caro, Lauri, and Zarb~\cite{CLZ19} gives
\begin{equation}\label{eq:mop_lower}
\operatorname{MOP}(n,k)\ge\frac{k-2}{k-1}n\qquad(k\ge3).
\end{equation}

The lower bound also follows by counting diagonals. In an outerplane
embedding of a maximal outerplanar graph $G$ on $n$ vertices, the outer
boundary is a cycle and the other $n-3$ edges are diagonals. Let $S$ be
the set of vertices of degree at least $k+3$, and put $a=|S|$. Each
vertex in $S$ is incident with at least $k+1$ diagonals. When $a\ge2$,
at most $2a-3$ diagonals have both ends in $S$, because the graph
induced by $S$ is outerplanar. Counting each diagonal at most once
and adding one for each diagonal with both endpoints in $S$ gives
\[
(k+1)a\le\sum_{v\in S}\bigl(\deg_G(v)-2\bigr)
\le (n-3)+(2a-3),
\]
so $(k-1)a\le n-6$. If $a=1$, then $n\ge k+4$ and hence
$1\le n/(k-1)$. The inequality $a\le n/(k-1)$ also holds when $a=0$.
The $n-a$ vertices outside $S$ all have degrees in $[2,k+2]$, so
$\operatorname{sp}(G,k)\ge n-a\ge (k-2)n/(k-1)$, yielding
\eqref{eq:mop_lower}.

The constructions in~\cite{CLZ19} yield $n/5+O(1)$ for $k=0$,
$n/3+O(1)$ for $k=1$, and $\frac{k-2}{k-1}n+O(1)$ for each fixed
$k\ge3$. To extend the bounds from the orders of the constructions to
arbitrary orders, one may use Lemma~\ref{lem:add_ear}. For $k=2$, the
companion paper~\cite[Theorem~21]{CSZ26a} gives
$\operatorname{MOP}(n,2)=4n/9+O(1)$. These results are used in
Section~\ref{sec:dtrees}.

\subsection[Structural and realizability results for maximal d-degenerate graphs and d-trees]{\raggedright Structural and realizability results for maximal $d$-degenerate graphs and $d$-trees}
For an ordering $v_1,\dots,v_n$, the \emph{back-degree} of $v_i$ is its number of neighbours among $v_1,\dots,v_{i-1}$; the \emph{forward degree} is its degree minus its back-degree. A $d$-degeneracy ordering is an ordering in which every back-degree is at most $d$.

The following standard structural characterization is due to Lick and White~\cite{LW70}; see also Bickle~\cite{Bickle12}.
\begin{lemma}\label{lem:basic}
Let $d\ge1$ and $n\ge d$.
\begin{enumerate}
\item[(i)] A $d$-degenerate graph of order $n$ has at most $dn-\binom{d+1}{2}$ edges.
\item[(ii)] A graph $G$ of order $n$ is maximal $d$-degenerate if and only if it is $d$-degenerate with $dn-\binom{d+1}{2}$ edges; equivalently, it has a construction order in which the first $d$ vertices induce $K_d$ and every subsequent vertex has back-degree exactly $d$.
\item[(iii)] If $G$ is maximal $d$-degenerate and $n\ge d+1$, then $\delta(G)=d$.
\end{enumerate}
\end{lemma}

The degree sequences of maximal $d$-degenerate graphs are characterized by Borowiecki et al.~\cite{BIMS95} and Bickle~\cite[Theorem~12]{Bickle12}.
\begin{theorem}[{\cite[Theorem 12]{Bickle12}}]\label{thm:deg_seq}
Let $d \ge 1$, $n \ge d+1$, and let $d_1 \le d_2 \le \dots \le d_n$ be integers. Then $(d_1, \dots, d_n)$ is the degree sequence of a maximal $d$-degenerate graph if and only if:
\begin{enumerate}
\item[(R1)] $\sum_{i=1}^n d_i = 2dn - d(d+1)$, and
\item[(R2)] $d \le d_i \le \min\{d+i-1, n-1\}$ for every $1 \le i \le n$.
\end{enumerate}
Equivalently, (R2) holds if and only if $d \le d_i \le n-1$ for all $i$ and $c_j := |\{i : d_i \le d+j\}| \ge j+1$ for all $0 \le j \le n-d-1$.
\end{theorem}

A \emph{$d$-tree} is obtained from $K_d$ by repeatedly adding a vertex adjacent to all vertices of an existing $d$-clique. Every $d$-tree is maximal $d$-degenerate. For $d\ge2$, however, the degree-sequence criterion in Theorem~\ref{thm:deg_seq} does not characterize $d$-trees; see Lotker et al.~\cite{LMNW06}. In every $d$-tree of order at least $d+1$, each vertex of degree $d$ is simplicial. Define
\[
\operatorname{MT}(n,d,k)=\min\{\operatorname{sp}(G,k):G\text{ is a }d\text{-tree of order }n\}.
\]
Thus $\operatorname{MD}(n,d,k)\le\operatorname{MT}(n,d,k)$. Every maximal outerplanar graph of order $n\ge3$ is a $2$-tree, so $\operatorname{MT}(n,2,k)\le\operatorname{MOP}(n,k)$.

The following two elementary consequences and the standard path-power core will be used repeatedly.
\begin{lemma}\label{lem:deg_d_indep}
If $G$ is maximal $d$-degenerate of order $n\ge d+1$ and $\deg(u)=d$, then $G-u$ is maximal $d$-degenerate. If $n\ge d+2$, the vertices of degree $d$ form an independent set.
\end{lemma}
\begin{proof}
The graph $G-u$ is $d$-degenerate with $dn-\binom{d+1}{2}-d$ edges, so Lemma~\ref{lem:basic}(ii) applies. If $n\ge d+2$ and $u,v$ are adjacent vertices of degree $d$, then $G-u$ is maximal $d$-degenerate of order at least $d+1$, contradicting $\delta(G-u)=d$ from Lemma~\ref{lem:basic}(iii).
\end{proof}
\begin{proposition}\label{prop:core}
For $N\ge d$, let $P_N^d$ be the graph on $\{1,\dots,N\}$ where $i$ and $j$ are adjacent if and only if $1\le|i-j|\le d$. Then $P_N^d$ is a $d$-tree with
\[
\deg(i)=\min\{i-1,d\}+\min\{N-i,d\}.
\]
For $N\ge2d$, exactly $2d$ vertices, namely $B(P_N^d)=\{1,\dots,d\}\cup\{N-d+1,\dots,N\}$, have degree smaller than $2d$ (taking values $d,d+1,\dots,2d-1$ twice each), while all other $N-2d$ vertices have degree $2d$.
\end{proposition}
\begin{proof}
In the natural ordering $1,\dots,N$, the first $d$ vertices form a clique, and each later vertex is joined to the clique on its preceding $d$ vertices. Counting neighbours to the left and right gives the degree formula.
\end{proof}

\subsection[A degree-sequence lower bound for MD(n,d,k)]{A degree-sequence lower bound for $\operatorname{MD}(n,d,k)$}
\begin{lemma}\label{thm:lower_bound}
For every $n\ge d+1$, $\operatorname{MD}(n,d,k)\ge s^*(n)$.
\end{lemma}
\begin{proof}
By Lemma~\ref{lem:basic}, a maximal $d$-degenerate graph has minimum degree $d$ and degree sum $2m$. If $\operatorname{sp}(G,k)=s$, Lemma~\ref{lem:packed} gives $\Sigma(n,s)\le2m$, and hence $s\ge s^*(n)$.
\end{proof}
\begin{theorem}[Explicit lower bound]\label{cor:lower_special}
Let $n \ge d+1$ and $t = \max\{1, \lceil 2d/(k+1) \rceil\}$. Then
\[
\operatorname{MD}(n,d,k) \ge \lceil f_t \rceil = \begin{cases}
\left\lceil \dfrac{n(k+1-d) + d(d+1)}{k+1} \right\rceil & \text{if } k \ge 2d-1, \\
\left\lceil \dfrac{2n(t(k+1)-d) + 2d(d+1)}{(k+1)t(t+1)} \right\rceil & \text{if } k \le 2d-2,
\end{cases}
\]
with $\lceil f_t\rceil=s^*(n)$ whenever $2x_n\ge t-1$. In particular, if $k+1$ divides $2d$, then $\operatorname{MD}(n,d,k) \ge \lceil (k+1)(n+d+1)/(2d+k+1) \rceil$.
\end{theorem}
\begin{proof}
Lemmas~\ref{lem:packed_optimization} and~\ref{thm:lower_bound} give the inequality and the cutoff. The first case sets $t=1$, and the divisibility case substitutes $th=2d$.
\end{proof}

\section[Exact value and threshold for MD(n,d,k)]{Exact value and threshold for $\operatorname{MD}(n,d,k)$}\label{sec:exact}
In this section we determine $\operatorname{MD}(n,d,k)$ for every $n \ge d+1$ and show that the lower bound $s^*(n)$ of Lemma~\ref{thm:lower_bound} is attained for all $n \ge d + th + 1$. For $n \le d+k+1$ all degrees lie in $[d, n-1]$, an interval of at most $h = k+1$ integers, so $\operatorname{MD}(n,d,k) = n$.
Write $B_s(r)=h\lfloor r/s\rfloor$ and $U_i = \min\{d+i-1, n-1\}$. Observe that $B_s(a) + B_s(b) \le B_s(a+b)$ and $B_s(r) \le r$ whenever $s \ge h$. For $s \ge 1$, let $\mathcal{F}_s$ be the set of integer vectors $D = (d_1, \dots, d_n)$ satisfying $d_1 = d$, $d_i \le d_{i+1}$, $d_i \le U_i$, and $d_{i+s} \ge d_i + h$ for all admissible $i$. By the packed-sequence criterion in Lemma~\ref{lem:packed} and the realizability characterization in Theorem~\ref{thm:deg_seq}, $\operatorname{MD}(n,d,k) \le s$ if and only if some $D \in \mathcal{F}_s$ has sum $2m$.
\begin{lemma}\label{cor:packed_realisable}
Let $n\ge d+2$ and let $s$ satisfy $\Sigma(n,s)=2m$. Then $P(n,s)$ is the degree sequence of a maximal $d$-degenerate graph if and only if $s\ge h$ and $p_n\le n-1$.
\end{lemma}
\begin{proof}
The sum condition is (R1), and it forces $s<n$ since $2m>nd$. If (R2) holds, then $p_{s+1}=d+h\le U_{s+1}\le d+s$, so $s\ge h$. The cap $p_n\le n-1$ also follows from (R2). Conversely, if $s\ge h$, then $h\lfloor(i-1)/s\rfloor\le i-1$ for every $i$. Together with $p_n\le n-1$, this gives (R2).
\end{proof}
\begin{lemma}\label{lem:interval_sums}
If $\mathcal{F}_s \neq \emptyset$, then $P(n,s)$ is the coordinatewise least element of $\mathcal{F}_s$, and $\mathcal{F}_s$ has a coordinatewise greatest element $M^{(s)}$. Moreover, the sums of elements in $\mathcal{F}_s$ fill the entire integer interval $[\Sigma(n,s), \sum M^{(s)}]$. Consequently,
\[
\operatorname{MD}(n,d,k)=\min\Bigl\{s:\mathcal{F}_s\ne\emptyset\text{ and }\Sigma(n,s)\le 2m\le\sum M^{(s)}\Bigr\}.
\]
\end{lemma}
\begin{proof}
By Lemma~\ref{lem:packed}, every $D \in \mathcal{F}_s$ satisfies $D \ge P(n,s)$ coordinatewise; since $\mathcal{F}_s \neq \emptyset$, $P(n,s)$ satisfies $p_i \le U_i$ and hence $P(n,s) \in \mathcal{F}_s$. Define $M_n, M_{n-1}, \dots, M_2$ recursively by $M_i = \min\{U_i, M_{i+1}, M_{i+s}-h\}$ (omitting terms with index greater than $n$) and set $M_1 = d$. Downward induction gives $M_i \ge d_i$ for every $D \in \mathcal{F}_s$, so $M^{(s)} := (M_1, \dots, M_n) \ge P(n,s)$ coordinatewise. To verify $M^{(s)} \in \mathcal{F}_s$, note that the defining inequalities at indices $i \ge 2$ hold directly by construction of $M_i$, while the constraints involving $M_1 = d$ read $M_2 \ge d$ and (when $1+s \le n$) $M_{1+s} \ge d+h$; both follow immediately from $M^{(s)} \ge P(n,s)$ and $P(n,s) \in \mathcal{F}_s$.
If $D \in \mathcal{F}_s$ with $D \neq M^{(s)}$, let $i \ge 2$ be the largest index with $d_i < M_i$. Increasing $d_i$ by $1$ preserves membership in $\mathcal{F}_s$: indeed $d_i+1 \le M_i \le U_i$, and the upper constraints involving $d_{i+1}$ and $d_{i+s}$ hold whenever those indices are at most $n$, since these entries already equal $M_{i+1}$ and $M_{i+s}$. The inequalities in which $d_i$ is on the larger side remain valid. Repeating this unit step from $P(n,s)$ to $M^{(s)}$ reaches every integer sum in $[\Sigma(n,s), \sum M^{(s)}]$.
\end{proof}
\begin{lemma}\label{lem:M_formula}
If $h\le s\le n-1$, the recursive vector in Lemma~\ref{lem:interval_sums} satisfies $M_i = n - 1 - \max\{n-i-d, B_s(n-i)\}$ for $2 \le i \le n$.
\end{lemma}
\begin{proof}
Downward induction on $i$ shows that $M_i = W_i := \min_{0 \le j \le \lfloor (n-i)/s \rfloor} (U_{i+js} - jh)$, because $W_n = U_n$, $W_{i+1} \ge W_i$ (as $U$ is nondecreasing), and every term of $W_i$ appears in $\min\{U_i, W_{i+s}-h\}$ and vice versa. Since $s \ge h$, in $U_{i+js} - jh = \min\{d+i-1+j(s-h), n-1-jh\}$ the first term is minimized at $j=0$ and the second at $j = \lfloor (n-i)/s \rfloor$. Thus $W_i = \min\{d+i-1, n-1-B_s(n-i)\}$, which equals the claimed expression.
\end{proof}
\begin{theorem}\label{thm:conditions}
Let $n \ge d+1$. Then $\operatorname{MD}(n,d,k)$ is the minimum of $n$ and of all integers $s$ with $h \le s \le n-1$ satisfying:
\begin{enumerate}
\item[(a)] $\sum_{r=0}^{n-1} B_s(r) \le dN$ (equivalently, $s \ge s^*(n)$),
\item[(b)] $B_s(n-1) \le N$ (equivalently, $s \ge s_b(n) := \lfloor (n-1)/(\lfloor N/h \rfloor + 1) \rfloor + 1$), and
\item[(c)] $\Phi(n,s) := \sum_{r=0}^{n-2} \max\{r-d, B_s(r)\} \le N^2$.
\end{enumerate}
\end{theorem}
\begin{proof}
If $s < \min\{h,n\}$, any $D \in \mathcal{F}_s$ would require $d_{s+1} \ge d+h > d+s \ge U_{s+1}$, so $\mathcal{F}_s = \emptyset$. Assume $h \le s \le n-1$. Since $\Sigma(n,s) = nd + \sum_{r=0}^{n-1} B_s(r)$ and $2m - nd = dN$, the inequality $\Sigma(n,s) \le 2m$ is (a), which means $s \ge s^*(n)$ by monotonicity of $\Sigma(n,s)$. Next, $\mathcal{F}_s \neq \emptyset$ if and only if $P(n,s) \le U$; for $i \le n-d$, $p_i = d + B_s(i-1) \le d+i-1$ since $s \ge h$, so $p_i \le n-1$ for all $i$ holds if and only if $p_n \le n-1$, which is (b), or $\lfloor (n-1)/s \rfloor \le \lfloor N/h \rfloor$, i.e., $s \ge s_b(n)$. Finally, by Lemma~\ref{lem:M_formula}, $\sum M^{(s)} = d + (n-1)^2 - \Phi(n,s)$, so $\sum M^{(s)} \ge 2m = 2dn - d(d+1)$ is equivalent to $\Phi(n,s) \le (n-1-d)^2 = N^2$, which is (c). Apply Lemma~\ref{lem:interval_sums}. In the range $n\le d+h$, no candidate $s<n$ satisfies all three conditions: if $s<h$ the feasible set is empty, while if $h\le s<n$, then $N=n-d-1<h$ and condition (b) fails, since $s_b(n)=n$. Thus the minimum in the theorem is indeed $n$ in this range.
\end{proof}
\begin{lemma}\label{lem:red_c}
If $n \ge d+k+2$, then $h \le s^*(n) \le n-1$ and $s_b(n) \le n-1$. Moreover, if $n \ge \max\{2d, d+2\}$, $h \le s \le n-1$, and condition \textup{(b)} of Theorem~\ref{thm:conditions} holds, then condition \textup{(c)} also holds.
\end{lemma}
\begin{proof}
For $h=1$, $s^*(n) \ge 1$ is immediate. For $h \ge 2$, set $\sigma_0 = h-1$ and write $n-1 = \lambda\sigma_0 + \rho_0$ with $0 \le \rho_0 < \sigma_0$ ($\lambda \ge 1$). Counting values of $\lfloor r/\sigma_0 \rfloor$ gives
\begin{equation}\label{eq:floor_sum}
\sum_{r=0}^{n-1} \left\lfloor \frac r\sigma_0 \right\rfloor = \frac{(\lambda-1)(n-1) + 2\lambda + (\lambda+1)\rho_0}{2} = \frac{(n-1-\rho_0)(n+1+\rho_0-\sigma_0)}{2\sigma_0}.
\end{equation}
We verify $h\sum_{r<n} \lfloor r/\sigma_0 \rfloor > dN$, which implies $\Sigma(n,\sigma_0) > 2m$ and hence $s^*(n) > \sigma_0$. If $\lambda = 1$, the sum is $n-\sigma_0$, and $f(n) = h(n-h+1) - d(n-d-1)$ is linear with $f(d+h+1) = 2h > 0$ and $f(2\sigma_0) = (h-d)^2 - (h-d) + 2d > 0$. If $\lambda \ge 2$, then $\sigma_0 \le (n-1)/2$, and direct subtraction from~\eqref{eq:floor_sum} gives
\[
\sum_{r=0}^{n-1}\left\lfloor\frac r\sigma_0\right\rfloor-\frac{n(n-\sigma_0)}{2\sigma_0}=\frac{(\rho_0+1)(\sigma_0-1-\rho_0)}{2\sigma_0}\ge0.
\]
Hence
\[
h\sum_{r<n}\left\lfloor\frac r\sigma_0\right\rfloor\ge\frac{n(n-\sigma_0)}2\cdot\frac h\sigma_0>\frac{n(n+1)}4\ge d(n-d-1),
\]
since $n(n+1)-4d(n-d-1)=(n-2d)^2+n+4d>0$. Furthermore, $\Sigma(n,n-1)=nd+h\le2m$ (as $h\le N\le dN$), so $s^*(n)\le n-1$, and $s_b(n)\le(n-1)/2+1\le n-1$, since $n\ge d+k+2\ge3$ gives $N=n-d-1\ge k+1=h$ and hence $\lfloor N/h\rfloor\ge1$.
For the second assertion, write $B=B_s$. Since $B(r)\ge0\ge r-d$ for $0\le r\le d$, we have $\max\{r-d,B(r)\}=B(r)$ for $r\le d$. Setting $r=d+\ell$ for $1\le\ell\le N-1$ (noting that $n-2=d+N-1$), we have $\max\{\ell,B(d+\ell)\}=\ell+(B(d+\ell)-\ell)^+$. Since $\sum_{\ell=1}^{N-1}\ell=\binom N2$ and $N^2-\binom N2=\binom{N+1}2$, condition (c) is equivalent to
\[
Q:=\sum_{r=0}^{d}B(r)+\sum_{\ell=1}^{N-1}(B(d+\ell)-\ell)^+\le\binom{N+1}{2}.
\]
Setting $j=N-\ell$, superadditivity of $B$ and condition (b) yield $B(d+\ell)\le B(n-1)-B(N-\ell)\le N-B(j)$, so $(B(d+\ell)-\ell)^+\le(j-B(j))^+=j-B(j)$ (as $B(j)\le j$ for $s\ge h$). Summing over $\ell=1,\dots,N-1$ gives
\[
Q\le\sum_{r=0}^{d}B(r)+\sum_{j=1}^{N-1}(j-B(j))=\binom N2+\sum_{r=0}^{d}B(r)-\sum_{j=0}^{N-1}B(j),
\]
since $B(0)=0$. Because $n\ge2d$, we have $N\ge d-1$. The difference $\sum_{r=0}^dB(r)-\sum_{j=0}^{N-1}B(j)$ is at most $0$ if $N\ge d+1$, equals $B(d)\le d=N$ if $N=d$, and equals $B(d-1)+B(d)\le B(2d-1)=B(n-1)\le N$ if $N=d-1$ by (b). Hence $Q\le\binom N2+N=\binom{N+1}2$.
\end{proof}
Combining Theorem~\ref{thm:conditions} and Lemma~\ref{lem:red_c} yields the exact value of $\operatorname{MD}(n,d,k)$ for all $n$.
\begin{theorem}\label{thm:all_n}
Let $d \ge 1$, $k \ge 0$, and $n \ge d+1$. Then
\[
\operatorname{MD}(n,d,k)=\begin{cases}
n&n\le d+k+1,\\
\max\{s^*(n),s_b(n)\}&n\ge\max\{2d,d+k+2\},\\
\min\{s\ge\max\{s^*(n),s_b(n)\}:\Phi(n,s)\le N^2\}&d+k+2\le n\le2d-1.
\end{cases}
\]
\end{theorem}
\begin{proof}
The first case is immediate, and the second follows directly from Theorem~\ref{thm:conditions} and Lemma~\ref{lem:red_c}. For $d+k+2\le n\le2d-1$, $s=n-1$ satisfies $B_{n-1}(r)=0$ for $r\le n-2$, giving $\Phi(n,n-1)=\binom N2\le N^2$, so the minimum exists and is at most $n-1$.
\end{proof}
Notice that $n\ge2d$ cannot be dropped in Lemma~\ref{lem:red_c}: for $(n,d,k)=(15,8,2)$, $s^*(15)=s_b(15)=5$, but $\Phi(15,5)=39>36=N^2$ and $\Phi(15,6)=30\le36$, giving $\operatorname{MD}(15,8,2)=6$. However, no exception occurs once $n\ge d+th+1$.
\begin{theorem}\label{thm:threshold}
For $n\ge d+th+1$, one has $\operatorname{MD}(n,d,k)=s^*(n)=\lceil f_{t_n}\rceil$. If also $2x_n\ge t-1$, then
\[
\operatorname{MD}(n,d,k)=\lceil f_t\rceil
=\left\lceil\frac{2n(th-d)+2d(d+1)}{ht(t+1)}\right\rceil.
\]
Consequently,
\[
\lim_{n\to\infty}\frac{\operatorname{MD}(n,d,k)}n
=\frac{2(th-d)}{ht(t+1)}.
\]
\end{theorem}
\begin{proof}
For any $n\ge d+1$, set $s=s^*(n)$ and let $q=\lfloor(n-1)/s\rfloor$ be the index of the last occupied block of $P(n,s)$. We claim that $q\le t$. This is immediate if $q\le1$. If $q\ge2$, then \eqref{eq:packed_sum} and $qs\le n-1$ give
\[
dN\ge h\left(qn-\binom{q+1}{2}s\right)
\ge h\left(\frac{(q-1)(n-1)}2+q\right).
\]
Since $N<n-1$, this implies $q-1<2d/h$, so $q\le t$.

Now assume $n\ge d+th+1$. Then $h q\le th\le N$, so condition~\textup{(b)} of Theorem~\ref{thm:conditions} holds for $s=s^*(n)$. Also $n\ge\max\{2d,d+k+2\}$ because $th\ge\max\{2d,h\}$. Theorem~\ref{thm:all_n} gives $\operatorname{MD}(n,d,k)=s^*(n)$. The formulas and the limit follow from Lemma~\ref{lem:packed_optimization}.
\end{proof}

\begin{example}[The asymptotic limit when $d=4$]\label{ex:d4}
For $d=4$, the limit in Theorem~\ref{thm:threshold} is
\[
\lim_{n\to\infty}\frac{\operatorname{MD}(n,4,k)}{n}
=\frac{2(t(k+1)-4)}{(k+1)t(t+1)},
\qquad t=\max\left\{1,\left\lceil\frac{8}{k+1}\right\rceil\right\}.
\]
The values for $0\le k\le9$ are as follows:
\[
\begin{array}{c|cccccccccc}
k&0&1&2&3&4&5&6&7&8&9\\ \hline
\displaystyle\lim_{n\to\infty}\frac{\operatorname{MD}(n,4,k)}n
&\frac19&\frac15&\frac5{18}&\frac13&\frac25&\frac49&\frac{10}{21}&\frac12&\frac59&\frac35
\end{array}
\]
For every $k\ge7$, one has $t=1$, so the formula simplifies to
\[
\lim_{n\to\infty}\frac{\operatorname{MD}(n,4,k)}n
=\frac{k-3}{k+1}.
\]
\end{example}

\section{Extremal constructions and degree sequences}\label{sec:constructions}
Theorems~\ref{thm:all_n} and~\ref{thm:threshold} give the exact minimum through the degree-sequence criterion. We give direct graph constructions with $k$-spread within a bounded additive error of this minimum for each fixed pair $(d,k)$, and then describe the extremal degree sequences.
\begin{lemma}\label{lem:add_vertices}
Let $H$ be maximal $d$-degenerate of order $N\ge d$, and let $G\supseteq H$ arise by adding new vertices $w_1,\dots,w_p$ sequentially so that each $w_i$ has exactly $d$ neighbours in $V(H)\cup\{w_1,\dots,w_{i-1}\}$. Then $G$ is maximal $d$-degenerate.
\end{lemma}
\begin{proof}
A construction order of $H$ followed by $w_1,\dots,w_p$ is a construction order of $G$; apply Lemma~\ref{lem:basic}(ii).
\end{proof}
\begin{lemma}\label{lem:biregular}
Let $A,B$ be disjoint nonempty sets and $a,b\ge0$ integers with $a|A|=b|B|$ and $a\le|B|$. There exists a simple bipartite graph with parts $A=\{x_0,\dots,x_{|A|-1}\}$ and $B=\{y_0,\dots,y_{|B|-1}\}$ in which every vertex of $A$ has degree $a$ and every vertex of $B$ has degree $b$.
\end{lemma}
\begin{proof}
If $a=0$, then $b=0$ and the empty edge set suffices. Otherwise, for $0\le e<a|A|$, add the edge $x_{\lfloor e/a\rfloor}y_{e\bmod|B|}$. Each $x_i$ receives the $a$ edges indexed by $e\in\{ia,\dots,ia+a-1\}$, whose residues modulo $|B|$ are pairwise distinct because $a\le|B|$; each residue in $\{0,\dots,|B|-1\}$ occurs $a|A|/|B|=b$ times.
\end{proof}
\begin{lemma}\label{lem:window_bound}
Let $V(G)$ be the disjoint union of $C_1,\dots,C_q$ and $X$, where every vertex in $C_j$ has degree $\tau_j$ and $|\tau_i-\tau_j|\ge k+1$ for $i\ne j$. Then $\operatorname{sp}(G,k)\le\max_j|C_j|+|X|$.
\end{lemma}
\begin{proof}
Any interval of $k+1$ consecutive integers contains at most one of the values $\tau_1,\dots,\tau_q$.
\end{proof}

\subsection[A uniform construction for all (d,k)]{A uniform construction for all $(d,k)$}
Let $t=\max\{1,\lceil2d/h\rceil\}$ and $r=\lceil d/h\rceil$, so $1\le r\le t$ and $(r-1)h<d\le rh$. We use $t+1$ levels $L_0,\dots,L_t$, where $L_j$ has target degree $d+jh$. Levels $L_0,\dots,L_{r-1}$ consist of new vertices (target degree $<2d$), while $L_r,\dots,L_t$ are chosen inside the core $H=P_{N_0}^d$ of Proposition~\ref{prop:core} (whose non-boundary vertices already have degree $2d$). The forward-edge demand of each vertex in $L_j$ is
\[
\varphi_j=jh\quad(0\le j\le r-1),\qquad \varphi_j=jh-d\quad(r\le j\le t).
\]
Set $D_t=td-ht(t-1)/2$ and write $\beta=D_t/\varphi_t=p/q$ in lowest terms.
\begin{lemma}\label{lem:plan_arith}
We have $\varphi_j\ge0$ for all $j$, $\varphi_t=th-d\ge d$, $D_t$ is an integer with $0<D_t\le d$, $0<\beta\le1$, $q\le\varphi_t<d+h$, and
\[
rd-\frac{hr(r-1)}2=\sum_{j=r}^{t-1}\varphi_j+D_t.
\]
\end{lemma}
\begin{proof}
For $j\ge r$, $jh-d\ge rh-d\ge0$, and $th\ge2d$ gives $\varphi_t\ge d$. Clearly $D_t\in\mathbb Z$, and $D_1=d$ for $t=1$. If $t\ge2$, then $0<2d-h(t-1)\le h$, so $D_t=t(2d-h(t-1))/2>0$. In this case $D_t\le d$ because
\[
D_t\le d\iff t(2d-h(t-1))\le2d\iff 2d\le ht,
\]
by the definition of $t$. In both cases $0<D_t\le d$, so $0<\beta\le d/\varphi_t\le1$, and $q\mid\varphi_t$ yields $q\le th-d<d+h$. The final identity is direct algebra.
\end{proof}
A \emph{plan} is a family of nonnegative integers $a_{ij}$ ($0\le i\le r-1$, $i<j\le t$) such that $\sum_{j>i}a_{ij}=d$ for every $i$, $\sum_{i<j}a_{ij}=\varphi_j$ for $1\le j\le t-1$, $\sum_{i=0}^{r-1}a_{it}=D_t$, and $p\mid a_{it}$ for every $i$. For $k\ge1$, a plan always exists: set $a_{i,i+1}=(i+1)h<d$ for $0\le i\le r-2$ (satisfying all demands $\varphi_1,\dots,\varphi_{r-1}$), set $a_{r-1,t}=D_t\le d$ (which is divisible by $p$, since $D_tq=p\varphi_t$ and $q\mid\varphi_t$), and set $a_{it}=0$ for $i<r-1$. The remaining row supplies $s'_i=d-(i+1)h>0$ ($0\le i\le r-2$) and $s'_{r-1}=d-D_t\ge0$ sum to $rd-hr(r-1)/2-D_t=\sum_{j=r}^{t-1}\varphi_j$ by Lemma~\ref{lem:plan_arith} (when $t=r=1$, this sum is empty and $s'_{r-1}=d-D_1=0$, so the residual distribution is vacuous). Because every $i\in\{0,\dots,r-1\}$ and every $j\in\{r,\dots,t-1\}$ automatically satisfy $i\le r-1<r\le j$, the permissible pairs form a complete bipartite graph, so the residual row supplies $s'_i$ can be distributed greedily across the core columns $j=r,\dots,t-1$ to meet all demands $\varphi_j$. This greedy allocation is integral and nonnegative throughout: all supplies and demands are nonnegative integers with equal total sum, and each row may send its remaining supply to any still-unsatisfied column. (For $k=0$, $r=d$ and $t=2d$; partitioning the new vertices into $s$ cliques of size $d$ corresponds to taking $a_{ii'}=1$ for $0\le i<i'\le d-1$ and $a_{i,d+i+1}=i+1$.)
\begin{theorem}\label{thm:uniform}
Let $k\ge1$, and let $\sigma$ and $\rho$ be integers with $\sigma\ge\lceil\max\{d,\varphi_t\}/q\rceil$ and $0\le\rho<tq+p$. Set $s=q\sigma$ and $b=p\sigma$. There exists a maximal $d$-degenerate graph $G$ of order
$n=(tq+p)\sigma+2d+\rho$ whose vertex set is the disjoint union of
$L_0,\dots,L_t,R,B$, with the following degrees:
\begin{itemize}
\item For $0\le j<t$, $L_j$ has $s$ vertices, each of degree $d+jh$.
\item $L_t$ has $b$ vertices, each of degree $d+th$.
\item $R$ has $\rho$ vertices, each of degree $2d$.
\item $B$ has $2d$ vertices, two of each degree $d,d+1,\dots,2d-1$.
\end{itemize}
The degrees in $R$ and $B$ may coincide with degrees in the levels.
Consequently,
\[
s+1\le s^*(n)\le\operatorname{MD}(n,d,k)\le\operatorname{sp}(G,k)\le s+2d+\rho,
\]
and $s/n\to q/(tq+p)=2(th-d)/(ht(t+1))$ as $n\to\infty$.
\end{theorem}
\begin{proof}
Take the core $H=P_{N_0}^d$ with $N_0=(t-r)s+b+2d+\rho$, and partition its $N_0-2d$ vertices of degree $2d$ into $L_r,\dots,L_{t-1}$ of size $s$, $L_t$ of size $b$, and $R$ of size $\rho$. Add new levels $L_{r-1},L_{r-2},\dots,L_0$ of size $s$ in that order. Using a plan $(a_{ij})$, join $L_i$ and $L_j$ ($i<j<t$) by an $a_{ij}$-regular bipartite graph, and join $L_i$ and $L_t$ by an $(a_{it},a_{it}q/p)$-biregular bipartite graph via Lemma~\ref{lem:biregular} (valid since $a_{ij}\le d\le s$ and $a_{it}\le D_t\le b$). By Lemma~\ref{lem:add_vertices}, $G$ is maximal $d$-degenerate because each $u\in L_i$ ($i<r$) has back-degree $\sum_{j>i}a_{ij}=d$. Moreover, $\deg(u)=d+\sum_{i'<i}a_{i'i}=d+\varphi_i$ for $u\in L_i$ ($i<r$), $\deg(v)=2d+\varphi_j=d+jh$ for $v\in L_j$ ($r\le j<t$), and $\deg(w)=2d+D_t/\beta=d+th$ for $w\in L_t$. With $B=B(H)$ and $X=B\cup R$ ($|X|=2d+\rho$), Lemma~\ref{lem:window_bound} gives $\operatorname{sp}(G,k)\le s+2d+\rho$. Finally, since $b=\beta s$ and $D_t=\beta\varphi_t$, Lemma~\ref{thm:lower_bound} gives
\[
s^*(n)\ge\lceil f_t\rceil=\left\lceil s+\frac{2(2d+\rho)(th-d)+2d(d+1)}{ht(t+1)}\right\rceil\ge s+1.
\]
\end{proof}
\begin{example}[Special cases]\label{ex:special_cases}
The lower bounds below follow from Theorem~\ref{cor:lower_special}. The
constructions specify their starting orders, and the displayed inequalities
hold for all $n\ge d+1$.
\begin{itemize}
\item \emph{$k=0$.}
For $n\ge4d+1$, write $n=(2d+1)s+2d+\rho$ with $s\ge1$ and
$0\le\rho\le2d$. Take $H=P_{(d+1)s+2d+\rho}^d$ and partition its
degree-$2d$ vertices into $Z_0,\dots,Z_d$ of size $s$ and a residual set of
size $\rho$. Index the $s$ vertices of each $Z_i$ and the $s$ new
$d$-cliques by $1,\dots,s$. In each new clique, join its $j$th vertex to
the vertex of the same index in each of $Z_1,\dots,Z_{d-j+1}$, for
$1\le j\le d$. Added in this order, each new vertex has $j-1$ earlier
neighbours in its clique and $d-j+1$ in the core. Thus the graph is
maximal $d$-degenerate by Lemma~\ref{lem:add_vertices}.

The new vertices have degrees $2d-1,\dots,d$ in each clique. The
vertices in $Z_0$ keep degree $2d$, and those of $Z_i$ receive
$d-i+1$ new neighbours for $1\le i\le d$. Away from the $2d+\rho$
boundary and residual vertices, there are therefore $s$ vertices of
each degree $d,d+1,\dots,3d$. Lemma~\ref{lem:window_bound} gives
$\operatorname{sp}(G,0)\le s+2d+\rho\le s+4d$. For $n\le4d$, use
$\operatorname{MD}(n,d,0)\le n$. In both ranges we obtain
\[
\frac{n+d+1}{2d+1}\le\operatorname{MD}(n,d,0)
<\frac{n}{2d+1}+4d.
\]

\item \emph{$k=1$.}
Here $t=d$, $r=\lceil d/2\rceil$, and $\beta=1$. Theorem~\ref{thm:uniform}
applies at every order $n=(d+1)s+2d+\rho$ with $s\ge d$ and
$0\le\rho\le d$, that is, for $n\ge d^2+3d$. Its $d+1$ levels each have
size $s$, with degrees $d,d+2,\dots,3d$. The exceptional $2d+\rho$
vertices give $\operatorname{sp}(G,1)\le s+2d+\rho\le s+3d$.

For $n\le3d$, use $\operatorname{MD}(n,d,1)\le n$. For the remaining
orders $3d+1\le n<d^2+3d$, we have $d\ge2$ and
$\operatorname{MD}(n,d,1)=\lceil f_{t_n}\rceil$ by
Theorem~\ref{thm:threshold}. Since $t_n\ge d/2$ and
$(j-d)(j-d-1)\ge0$ for every integer $j$, the coefficient
$(2j-d)/(j(j+1))$ is at most $1/(d+1)$ for $j\ge1$. Consequently,
\[
 f_{t_n}\le \frac{n}{d+1}
       +\frac{d(d+1)}{t_n(t_n+1)}
 <\frac{n}{d+1}+4.
\]
Together the three ranges yield
$n/(d+1)+1\le\operatorname{MD}(n,d,1)<n/(d+1)+3d$.

\item \emph{$k\ge2d-1$.}
Here $t=r=1$, $\varphi_1=h-d$, and $D_1=d$. In
Theorem~\ref{thm:uniform}, the two levels of sizes $s$ and $b$ are joined
by a $(d,h-d)$-biregular graph. This construction covers every order
$n\ge(q+p)\lceil(h-d)/q\rceil+2d$ and gives
$\operatorname{MD}(n,d,k)=\frac{h-d}{h}n+O(1)$.

\item \emph{$d=2,\ k=2$.}
Here $t=2$, $r=1$, and $\beta=1/4$. The levels of
Theorem~\ref{thm:uniform} have sizes $4\sigma,4\sigma,\sigma$ and degrees
$2,5,8$, respectively. The theorem covers every order
$n=9\sigma+4+\rho$ with $\sigma\ge1$ and $0\le\rho\le8$, that is,
$n\ge13$. Its bound is
\[
 \operatorname{sp}(G,2)\le4\sigma+4+\rho
 =\frac{4n}{9}+\frac{5(4+\rho)}9<\frac{4n}{9}+9.
\]
For $3\le n\le12$, the same upper bound follows from
$\operatorname{MD}(n,2,2)\le n$. Thus
$(4n+6)/9\le\operatorname{MD}(n,2,2)<4n/9+9$.
\end{itemize}
\end{example}

\subsection{Extremal degree sequences}\label{sec:extremal_sequences}
A maximal $d$-degenerate graph $G$ of order $n$ is \emph{extremal} if $\operatorname{sp}(G,k)=\operatorname{MD}(n,d,k)$. Throughout this subsection, let $s=\operatorname{MD}(n,d,k)$ and $E=2m-\Sigma(n,s)\ge0$.
\begin{theorem}\label{thm:extremal_seq}
For every $n\ge d+1$, one has $E=0$ if and only if $s=f_\tau$ for some integer $\tau\ge1$. In that case $P(n,s)$ is the unique extremal degree sequence.
\end{theorem}
\begin{proof}
Let $\ell=\lfloor n/s\rfloor\ge1$, the number of full packed blocks. By~\eqref{eq:packed_sum},
\[
\Sigma(n,s)-nd=h\left(\ell n-\binom{\ell+1}{2}s\right).
\]
Thus $E=0$ implies $s=f_\ell$. Conversely, if $s=f_\tau$, then $h(\tau n-\binom{\tau+1}{2}s)=dN$, and~\eqref{eq:packed_sum} gives $\Sigma(n,s)-nd\ge dN$. The reverse inequality follows from $s\ge s^*(n)$, so $E=0$. Every extremal degree sequence dominates $P(n,s)$ coordinatewise by Lemma~\ref{lem:packed}. When $E=0$ their sums coincide, so every extremal graph has degree sequence $P(n,s)$. An extremal graph exists by the definition of $s$.
\end{proof}
For arbitrary $E$, write $D=P(n,s)+a$. By Theorem~\ref{thm:deg_seq} and Lemma~\ref{lem:packed}, $D$ is an extremal degree sequence if and only if $a=(a_1,\dots,a_n)$ is an integer vector satisfying
\begin{enumerate}
\item[(i)] $a_1=0$;
\item[(ii)] $a_{i+1}\ge a_i$ if $s\nmid i$, and $a_{i+1}\ge a_i-h$ if $s\mid i$, for $1\le i<n$;
\item[(iii)] $a_{i+s}\ge a_i$ for $1\le i\le n-s$;
\item[(iv)] $p_i+a_i\le U_i$ for $1\le i\le n$; and
\item[(v)] $\sum_{i=1}^{n}a_i=E$.
\end{enumerate}
Conditions (i), (ii), and (iv) give a nondecreasing sequence satisfying (R2), while (v) gives (R1). Since $p_{i+s}-p_i=h$, condition (iii) gives $\operatorname{sp}(D,k)\le s$, and equality follows from the definition of $s$. Conversely, each condition follows from the corresponding requirement on $D$.

Conditions (i)--(iii) imply $a_i\ge0$. If $a_i\ge1$, then $a_{i+js}\ge1$ for every $j\ge0$ with $i+js\le n$. In particular, $a_i=0$ for all $i\le n-Es$. Moreover, in the range $n\ge d+th+1$, Theorem~\ref{thm:threshold} gives $s=\lceil f_{t_n}\rceil$. Taking $\tau=t_n$ in~\eqref{eq:packed_sum} yields
\[
\sum_{i=1}^n a_i=E
\le h\binom{t_n+1}{2}(s-f_{t_n})
< h\binom{t_n+1}{2}\le h\binom{t+1}{2}.
\]
Thus, for fixed $d$ and $k$, the total increment and the number of entries that differ from $P(n,s)$ are bounded independently of $n$.

\section[Comparison with d-trees and maximal outerplanar graphs]{\raggedright Comparison with $d$-trees and maximal outerplanar graphs}\label{sec:dtrees}
\subsection{Maximal outerplanar graphs}
We use $\operatorname{MD}(n,2,k)\le\operatorname{MT}(n,2,k)\le\operatorname{MOP}(n,k)$ for $n\ge3$ and the earlier outerplanar bounds in Section~\ref{sec:earlier_spread}.
\begin{lemma}\label{lem:add_ear}
If $G'$ arises from $G$ by adding a vertex joined to $j$ vertices, then $\operatorname{sp}(G',k)\le\operatorname{sp}(G,k)+j+1$. Consequently, $\operatorname{MD}(n+1,d,k)\le\operatorname{MD}(n,d,k)+d+1$ for $n\ge d+1$, and $\operatorname{MOP}(n+1,k)\le\operatorname{MOP}(n,k)+3$ for $n\ge3$.
\end{lemma}
\begin{proof}
Only the new vertex and its $j$ neighbours can contribute to the increase in a window count, so the increase is at most $j+1$. For a maximal $d$-degenerate graph, attach the vertex to any $d$ vertices and use Lemma~\ref{lem:add_vertices}. For a maximal outerplanar graph, attach it to the endpoints of an edge on the outer face.
\end{proof}
\begin{corollary}\label{cor:mop_compare}
Let $c_0=1/5$, $c_1=1/3$, $c_2=4/9$, and $c_3=1/2$.
\begin{enumerate}
\item[(i)] For $0\le k\le3$, each of $\operatorname{MD}(n,2,k)$, $\operatorname{MT}(n,2,k)$, and $\operatorname{MOP}(n,k)$ equals $c_k n+O(1)$.
\item[(ii)] For $k\ge4$ and $n\ge3$,
\[
\operatorname{MOP}(n,k)-\operatorname{MD}(n,2,k)
\ge \frac{k-3}{(k-1)(k+1)}\,n-3.
\]
For each fixed $k\ge4$, this difference equals $\frac{k-3}{(k-1)(k+1)}n+O(1)$.
\end{enumerate}
\end{corollary}
\begin{proof}
For (i), Theorem~\ref{thm:threshold} gives $\operatorname{MD}(n,2,k)=c_k n+O(1)$. The upper bound for $\operatorname{MOP}(n,k)$ in Section~\ref{sec:earlier_spread} and the inclusions give the other two estimates.

For (ii), put $h=k+1\ge5$. If $n\ge h+3$, Theorem~\ref{thm:threshold} gives
\[
\operatorname{MD}(n,2,k)=\left\lceil(1-2/h)n+6/h\right\rceil<(1-2/h)n+3.
\]
If $n\le h+2$, then $\operatorname{MD}(n,2,k)\le n$ and $2n/h\le2+4/h<3$, giving the same upper bound. Subtract this upper bound from~\eqref{eq:mop_lower}. The asymptotic equality follows from the expression for $\operatorname{MD}(n,2,k)$ and the matching estimate for $\operatorname{MOP}(n,k)$ in Section~\ref{sec:earlier_spread}.
\end{proof}

\subsection[Constructions for d-trees]{Constructions for $d$-trees}
We first give two path-power constructions. The first applies when $t=1$. The second realizes the packed optimum for a progression of orders when $(d,k)=(2,2)$.
\begin{theorem}\label{thm:dtree_t1}
Let $k\ge2d-1$ (so $t=1$). There exists a constant $c=c(d,k)$ such that $\operatorname{MT}(n,d,k)\le s^*(n)+c$ for all sufficiently large $n$. In particular, $\lim_{n\to\infty}\operatorname{MT}(n,d,k)/n=(k+1-d)/(k+1)=\lim_{n\to\infty}\operatorname{MD}(n,d,k)/n$.
\end{theorem}
\begin{proof}
Write $h-d=\mu d+\rho'$ with $\mu\ge1$ and $0\le\rho'<d$. For each $N_0\ge2d$, take $H=P_{N_0}^d$ on $z_0,\dots,z_{N_0-1}$, in which each window $W_j=\{z_j,\dots,z_{j+d-1}\}$ ($0\le j\le N_0-d$) is a $d$-clique. Attach $m_j=\mu+[j\bmod d<\rho']$ new vertices to each $W_j$ to form a $d$-tree $G_{N_0}$ of order $n_{N_0}=N_0+|V_{\mathrm{new}}|$. Every new vertex has degree $d$, while each $z_i$ ($d\le i\le N_0-d-1$) lies in $d$ windows and receives $\mu d+\rho'=h-d$ new neighbours, attaining degree $2d+h-d=d+h$. Excluding the $2d$ boundary vertices of $H$, all degrees are $d$ (multiplicity $|V_{\mathrm{new}}|$) or $d+h$ (multiplicity $N_0-2d$). Since $\mu\ge1$ and $d\ge1$, we have $|V_{\mathrm{new}}|\ge\mu(N_0-d+1)\ge N_0-d+1>N_0-2d$, so Lemma~\ref{lem:window_bound} yields $\operatorname{sp}(G_{N_0},k)\le|V_{\mathrm{new}}|+2d$. Because $|V_{\mathrm{new}}|\le(N_0-d+1)(h-d)/d+\rho'\le\frac{h-d}{d}N_0+d$ and $n_{N_0}=N_0+|V_{\mathrm{new}}|$, solving for $|V_{\mathrm{new}}|$ gives $|V_{\mathrm{new}}|\le\frac{h-d}{h}n_{N_0}+\frac{d^2}{h}\le\frac{h-d}{h}n_{N_0}+d$, while $s^*(n_{N_0})\ge\frac{h-d}{h}n_{N_0}$ by Lemma~\ref{thm:lower_bound}; hence $\operatorname{sp}(G_{N_0},k)<s^*(n_{N_0})+3d$.
For sufficiently large $n$, choose $N_0$ such that $n_{N_0}\le n<n_{N_0+1}$; since $n_{N_0+1}-n_{N_0}=1+m_{N_0-d+1}\le\mu+2$, we have $n-n_{N_0}\le\mu+1$. Because $t=1$, Lemma~\ref{lem:packed_optimization} gives $s^*(n_{N_0})=\lceil(n_{N_0}(h-d)+d(d+1))/h\rceil$, which is nondecreasing in $n_{N_0}$, so $s^*(n_{N_0})\le s^*(n)$. Repeatedly adding $n-n_{N_0}$ vertices joined to a $d$-clique of $G_{N_0}$ yields a $d$-tree $G$ of order $n$ with $\operatorname{sp}(G,k)\le\operatorname{sp}(G_{N_0},k)+(\mu+1)(d+1)\le s^*(n)+3d+(\mu+1)(d+1)$ by Lemma~\ref{lem:add_ear}.
\end{proof}
\begin{theorem}\label{thm:dtree_22}
For every $n\equiv3\pmod9$ with $n\ge12$, there exists a $2$-tree $G$ of order $n$ with degree sequence $P(n,s^*(n))$, where $s^*(n)=(4n+6)/9$. Consequently, $\operatorname{MT}(n,2,2)=\operatorname{MD}(n,2,2)=(4n+6)/9$ for all such $n$.
\end{theorem}
\begin{proof}
Take $H=P_{N_0}^2$ on $z_0,\dots,z_{N_0-1}$ with $N_0=10\mu+5\varepsilon+6$ ($\mu\ge0$, $\varepsilon\in\{0,1\}$), and let $e(i,j)$ denote the number of degree-$2$ vertices attached to the core edge $z_iz_j$ ($1\le|i-j|\le2$). Partition $\{0,\dots,N_0-1\}$ into disjoint blocks: the left boundary $\{0,1,2\}$, $\mu$ interior blocks $B_q=\{3+10q,\dots,12+10q\}$ ($0\le q<\mu$), an optional block $B^*=\{3+10\mu,\dots,7+10\mu\}$ if $\varepsilon=1$, and the right boundary $\{N_0-3,N_0-2,N_0-1\}$. Set all $e(i,j)=0$ except within each block:
\begin{itemize}
\item On $\{0,1,2\}$, set $e(0,1)=2$ and $e(0,2)=1$. The base degrees are $2,3,4$, and the added neighbours give degree $5$ at each vertex. Multiple attachments to a core edge use distinct new vertices. Symmetrically, on $\{N_0-3,N_0-2,N_0-1\}$, set $e(N_0-2,N_0-1)=2$ and $e(N_0-3,N_0-1)=1$, giving degrees $5,5,5$.
\item On each $10$-vertex block $B_q=\{b,\dots,b+9\}$, set $e(b,b+2)=4$ and $e(b+1,b+3)=e(b+4,b+5)=e(b+6,b+7)=e(b+8,b+9)=1$ ($8$ new vertices). Since all vertices of $B_q$ have base degree $4$ in $P_{N_0}^2$, $z_b$ and $z_{b+2}$ receive $4$ new neighbours (degree $8$) while the other $8$ vertices receive $1$ new neighbour (degree $5$).
\item If $\varepsilon=1$, on $B^*=\{c,\dots,c+4\}$, set $e(c+2,c)=e(c+2,c+1)=e(c+2,c+3)=e(c+2,c+4)=1$ ($4$ new vertices), giving $z_{c+2}$ degree $4+4=8$ and the other $4$ vertices degree $4+1=5$.
\end{itemize}
The construction adds $6+8\mu+4\varepsilon$ vertices of degree $2$. Thus $n=18\mu+9\varepsilon+12$, and its degree counts are $n_2=n_5=8\mu+4\varepsilon+6=(4n+6)/9$ and $n_8=2\mu+\varepsilon$. These are the packed counts for $s=(4n+6)/9$, and the constructed graph has spread $s$ because the three degree values are separated by $3$. Lemmas~\ref{lem:packed_optimization} and~\ref{thm:lower_bound} give $s^*(n)\ge f_2=(4n+6)/9$ throughout the progression, including at $n=12$. Therefore $\operatorname{MT}(n,2,2)=\operatorname{MD}(n,2,2)=s^*(n)=s$.
\end{proof}
For the general construction when $h\ge d$, we prescribe forward degrees via slot durations. Fix $L\ge1$ and, for each slot $j\in\{1,\dots,d\}$, positive integers $g_{j,0},\dots,g_{j,r_j}$ summing to $L$. Assume that all change times $\tau_{j,i}=g_{j,0}+\dots+g_{j,i}$ ($0\le i<r_j$) are pairwise distinct. Start from $K_d$ on $a_1,\dots,a_d$ with slot $j$ holding $a_j$. For $\ell=1,\dots,L$, join a new vertex $x_\ell$ to the $d$ current holders. If $\ell=\tau_{j,i}$, let $x_\ell$ replace the holder of slot $j$. Otherwise $x_\ell$ remains a vertex of degree $d$.
\begin{lemma}\label{lem:slots}
The resulting graph $G$ in the above construction is a $d$-tree of order $n=d+L$ whose degree multiset consists of $d-1+g_{j,0}$ and $d+g_{j,i}$ ($1\le i\le r_j$, $1\le j\le d$), together with $L-\sum_{j=1}^d r_j$ vertices of degree $d$.
\end{lemma}
\begin{proof}
At every step the $d$ current holders induce a $d$-clique, so $G$ is a $d$-tree. The holder of slot $j$ during $(\tau_{j,i-1},\tau_{j,i}]$ receives $g_{j,i}$ forward edges, with the conventions $\tau_{j,-1}=0$ and $\tau_{j,r_j}=L$, giving the stated degrees.
\end{proof}
\begin{theorem}\label{thm:dtree_large_k}
For $h=k+1\ge d$ and $n\ge d+1$,
\[
\operatorname{MD}(n,d,k)\le\operatorname{MT}(n,d,k)\le s^*(n)+2d
\le\operatorname{MD}(n,d,k)+2d.
\]
In particular, the two asymptotic minima agree for every $k\ge d-1$.
\end{theorem}
\begin{proof}
Let $s=s^*(n)$. If $n\le2d+1$, the upper bound follows from $\operatorname{MT}(n,d,k)\le n\le s+2d$. Assume $n\ge2d+2$ and set $L=n-d$.

List the positive packed increments $p_i-d$ in nonincreasing order $w_1,\dots,w_{n-s}$, padded with zeros. Assign $w_{j+md}$ to slot $j$ for $1\le j\le d$ and $m\ge0$, ignoring zeros. Let $\sigma_j$ be the sum in slot $j$. The sums are nonincreasing in $j$, and $w_{d+md}\ge w_{j+(m+1)d}$ gives
\begin{align*}
\sigma_j-\sigma_d
&=\sum_{m\ge0}(w_{j+md}-w_{d+md})\\
&\le\sum_{m\ge0}(w_{j+md}-w_{j+(m+1)d})=w_j.
\end{align*}
Also $\sum_{j=1}^d\sigma_j=\Sigma(n,s)-nd\le d(L-1)$, so $\sigma_d\le L-1$. Thus the excess of $\sigma_j$ over $L-d-1$ is at most $w_j+d$. Remove the largest entry $w_j$ if the sum exceeds $L-d-1$. If another removal is needed, the next entry is at least $h\ge d$, so it suffices. A slot with no entries left meets the target because $L-d-1\ge0$. Write $\sigma'_j$ for the remaining sum and $R\le2d$ for the total number of removals.

Use initial duration $g_{j,0}=j$, followed by the retained increments in slot $j$ and the final duration $L-j-\sigma'_j\ge1$. All change times in slot $j$ are congruent to $j$ modulo $h$, because each retained increment is a multiple of $h$. The residues of the $d$ slots are distinct. Lemma~\ref{lem:slots} gives a $d$-tree of order $n$.

The $n-s-R$ retained increments give that many degrees matching entries above $d$ of $P(n,s)$. There are $n-s-R+d$ changes, so exactly $L-(n-s-R+d)=s+R-2d$ new vertices never hold a slot and have degree $d$. Since $R\le2d$, these degrees all match entries of $P(n,s)$. The $n-2d$ matched entries contribute at most $s$ degrees to any window. Adding the $2d$ initial and final holders proves the bound. The limit follows from Theorem~\ref{thm:threshold}.
\end{proof}

For $k=0$, write $n=(2d+1)s+\rho$, with $0\le\rho\le2d$. For $s\ge1$, take the core $H=P_{(d+1)s+\rho}^d$ and partition its first $(d+1)s$ vertices into consecutive blocks of $d+1$. In each block, name the first $d$ vertices $c_1,\dots,c_d$ and add $w_1,\dots,w_d$ in order, joining $w_j$ to the clique $\{w_1,\dots,w_{j-1}\}\cup\{c_1,\dots,c_{d-j+1}\}$. The added vertices have degrees $2d-1,\dots,d$. The core vertices in each block receive increments $d,d-1,\dots,1,0$, so, away from the core boundary, their degrees are $3d,3d-1,\dots,2d$. The at most $2d$ boundary vertices and the $\rho$ vertices outside the blocks contribute at most $2d+\rho$ exceptional degrees. Thus $\operatorname{sp}(G,0)\le s+2d+\rho$, giving the asymptotic upper bound for every order. Theorem~\ref{thm:threshold} gives the matching coefficient $1/(2d+1)$.

For $(d,k)=(3,1),(4,1),(4,2)$, use periodic slot patterns in Lemma~\ref{lem:slots}. Start each slot with its specified initial duration, then repeat its block of durations. Keep only the change times strictly below $L=n-d$ and let the last duration end at $L$. Across the slots the blocks have a common period $M$. The change-time residues include the initial change time. The initial and final holders and the incomplete periods contribute only $O(1)$ to the degree counts.
\begin{itemize}
\item For $(d,k)=(3,1)$, use initial durations $(2,1,3)$ and repeating blocks $(2,2,4,2,2,4)$, $(4,6,6)$, and $(4,6,6)$ of period $16$. The three residue sets are $\{2,4,6,10,12,14\}$, $\{1,5,11\}$, and $\{3,7,13\}$. Per period, there are four occurrences of each of the durations $2,4,6$ and four steps with no replacement. Thus the four degree values $3,5,7,9$ each have asymptotic density $1/4$.
\item For $(d,k)=(4,1)$, use initial durations $(2,6,1,3)$ and blocks $(2,8)$, $(2,8)$, $(4,6)$, and $(4,6)$ of period $10$. The residue sets are $\{2,4\}$, $\{6,8\}$, $\{1,5\}$, and $\{3,7\}$. Each of the durations $2,4,6,8$ occurs twice, and there are two steps with no replacement. The degree values $4,6,8,10,12$ each have asymptotic density $1/5$.
\item For $(d,k)=(4,2)$, the initial durations, repeating blocks, and change-time residues are
\[
\begin{array}{c|c|c|c}
\text{Slot}&\text{Initial duration}&\text{Repeating block}&\text{Residues modulo }18\\ \hline
1&3&(3,6,9)&\{3,6,12\}\\
2&9&(6,3,9)&\{0,9,15\}\\
3&1&(3,3,6,6)&\{1,4,7,13\}\\
4&2&(3,6,9)&\{2,5,11\}
\end{array}
\]
Per period, there are five durations of length $3$, five of length $6$, three of length $9$, and five steps with no replacement. The degree values $4,7,10,13$ therefore have asymptotic densities $5/18,5/18,5/18,3/18$, respectively.
\end{itemize}
In each case the residue sets are pairwise disjoint, and the degree values displayed are $h$ apart. The constructions attain the coefficients in Theorem~\ref{thm:threshold}, including the $(4,2)$ value in Example~\ref{ex:d4}.

\begin{corollary}\label{cor:dtree_summary}
The two limits
\[
\lim_{n\to\infty}\frac{\operatorname{MT}(n,d,k)}n
\quad\text{and}\quad
\lim_{n\to\infty}\frac{\operatorname{MD}(n,d,k)}n
\]
agree for all $k$ when $d\le4$, for $k=0$ and every $d$, and for $k\ge d-1$ and every $d$. For every fixed $k\ge4$, the maximal outerplanar minimum exceeds the $2$-tree minimum by $\frac{k-3}{(k-1)(k+1)}n+O(1)$.
\end{corollary}
\begin{proof}
For $d=1$ both graph classes consist of trees. The other cases follow from Theorem~\ref{thm:dtree_large_k} and the preceding constructions. For $d=2$ and $k\ge4$, combine Theorem~\ref{thm:dtree_large_k} with Corollary~\ref{cor:mop_compare}(ii).
\end{proof}

\subsection[The exact comparison for 2-trees]{The exact comparison for $2$-trees}\label{sec:exact_2trees}
\begin{theorem}\label{thm:exact_2trees}
For $n\ge3$ and $k\ge0$,
\[
\operatorname{MT}(n,2,k)-\operatorname{MD}(n,2,k)=
\begin{cases}
1 & \text{if }(n,k)=(9,2),\\
1 & \text{if }k\ge3\text{ and }n=2k+5,\\
0 & \text{otherwise.}
\end{cases}
\]
\end{theorem}
\begin{proof}
By Bose et al.~\cite[Theorem~1]{BDKLMWW08}, a sequence of $n$ integers is a $2$-tree degree sequence exactly when its sum is $4n-6$, its maximum is at most $n-1$, its minimum is $2$ with multiplicity at least two, and it satisfies two further conditions. It cannot have exactly four entries above $2$ that are all equal to a common value at least $5$, and, if all entries are even, it must have at least $n/3+1$ entries equal to $2$. We use $a^b$ to denote $b$ copies of $a$.

First let $h\ge4$. For $n\le h+2$ both minima are $n$, as all degrees lie in $[2,n-1]$. For $n\ge h+3$, write
\[
b=\left\lfloor\frac{2n-6}{h}\right\rfloor,\qquad
s=n-b,\qquad E=2n-6-hb.
\]
Here $s=\operatorname{MD}(n,2,k)$ by Theorem~\ref{thm:threshold}. Start with $s$ entries equal to $2$ and $b$ entries equal to $h+2$. Put $u=n-h-3$, so each of the $b$ entries can receive an increment up to $u$ without exceeding $n-1$. If $b=2$, then $E=2u$ and both entries can be increased to $n-1$. If $b\ge3$, then $u\ge h/2$ and $bu\ge E$, so we can distribute the remainder $E$. In the case $b=4$ and $E>0$, we have $u\ge h$, so add all of $E$ to a single entry. Since $s\ge(n+3)/2$, the degree-$2$ multiplicity satisfies the criterion even if all entries are even. Also $b\le s$, and no window can contain both degree $2$ and a degree of at least $h+2$. The resulting sequence attains spread $s$ whenever $b\ne4$ or $E>0$.

If $b=4$ and $E=0$, then $n=2h+3=2k+5$. Theorem~\ref{thm:extremal_seq} forces the sequence $(2^{n-4},(h+2)^4)$ at spread $s$. It fails the criterion. The sequence $(2^{n-3},(h+2)^2,n-1)$ satisfies the criterion and has spread $n-3=s+1$.

Now let $h\in\{1,2,3\}$ and $n\ge17$. Then $s=s^*(n)=\operatorname{MD}(n,2,k)$, and the fixed index $t$ is a maximizer by Lemma~\ref{lem:packed_optimization}. Add $E=2m-\Sigma(n,s)$ to the last entry of $P(n,s)$. This preserves the separation inequalities of Lemma~\ref{lem:packed}. The original last entry is at most $2+th$ by the proof of Theorem~\ref{thm:threshold}, and $E<h\binom{t+1}{2}$ by the bound in Section~\ref{sec:extremal_sequences}. As $t=4,2,2$ for $h=1,2,3$, respectively, the new maximum is at most $15,11,16$, respectively, and hence at most $n-1$. At fixed $n$, $s^*(n)$ is nondecreasing in $h$, so $s\le\lceil(4n+6)/9\rceil$, the value for $h=3$. This gives at least five entries above $2$. For $h\ge2$, monotonicity and the bound for $h=2$ give $s\ge n/3+1$. For $h=1$, we have $s\ge\lceil(n+3)/5\rceil$, and the adjusted sequence contains a degree-$3$ entry, so the all-even condition does not apply. This proves realizability and equality for $n\ge17$.

For $3\le n\le16$, Theorem~\ref{thm:all_n} gives the following values of $s=\operatorname{MD}(n,2,k)$:
\[
\begin{array}{c|rrrrrrrrrrrrrr}
n&3&4&5&6&7&8&9&10&11&12&13&14&15&16\\ \hline
h=1&3&2&2&2&3&3&3&3&3&3&4&4&4&4\\
h=2&3&4&3&3&4&4&4&5&5&5&6&6&6&7\\
h=3&3&4&5&4&5&5&5&6&6&6&7&7&8&8
\end{array}
\]
When $s=n$, any $2$-tree suffices. In the remaining entries of the table, adding $2m-\Sigma(n,s)$ to the last entry of $P(n,s)$ meets the criterion except at $(n,h)=(7,1),(7,3),(9,3)$. For the two order-$7$ cases, use $(2^3,3^2,4,6)$ and $(2^5,6^2)$, respectively. For $(n,h)=(9,3)$, Theorem~\ref{thm:extremal_seq} forces $(2^5,5^4)$ at $s=5$. The criterion excludes it, and $(2^6,6^3)$ attains spread $6$.
\end{proof}

\section{Concluding remarks and open problem}\label{sec:concluding}
The packed lower bound determines $\operatorname{MD}(n,d,k)$ from the threshold in Theorem~\ref{thm:threshold} onward. Separate realizability constraints arise in subclasses, as illustrated by Theorem~\ref{thm:exact_2trees} and by the corresponding problem for maximal planar graphs~\cite{CSZ26b}. For $d$-trees, the asymptotic problem can be phrased in terms of limits for every $(d,k)$.

\begin{proposition}\label{prop:dtree_limit}
For every $d\ge1$ and $k\ge0$, the limit of $\operatorname{MT}(n,d,k)/n$ as $n\to\infty$ exists.
\end{proposition}
\begin{proof}
A $d$-tree admits a construction starting from any of its $d$-cliques. To see this, induct on the order and delete the last vertex $v$ of a construction, whose neighbours in the smaller tree form a $d$-clique $C$. If the desired initial clique avoids $v$, apply induction to the smaller tree and add $v$ last. If it contains $v$, start from the desired clique, add the unique missing vertex of $C$, and then follow a construction of the smaller tree starting from $C$.

Take extremal $d$-trees of orders $n_1,n_2\ge d+1$ and identify a $d$-clique of each. The two constructions starting at the common clique show that the result is a $d$-tree of order $n_1+n_2-d$. Only the degrees at the common clique can differ from their values in the original graphs. Therefore
\[
\operatorname{MT}(n_1+n_2-d,d,k)
\le \operatorname{MT}(n_1,d,k)+\operatorname{MT}(n_2,d,k)+d.
\]
The sequence $A_\ell=\operatorname{MT}(d+\ell,d,k)+d$ for $\ell\ge1$ is subadditive. By Fekete's lemma, $A_\ell/\ell$ has a limit, which is also the limit of $\operatorname{MT}(n,d,k)/n$.
\end{proof}

\begin{problem}\label{prob:dtree}
Do the limits of $\operatorname{MT}(n,d,k)/n$ and $\operatorname{MD}(n,d,k)/n$ agree for every $(d,k)$?
\end{problem}
By Corollary~\ref{cor:dtree_summary}, the remaining cases are $d\ge5$ and $1\le k\le d-2$. Theorem~\ref{thm:dtree_large_k} gives an additive bound of $2d$ for $k\ge d-1$. More strongly, we conjecture that $\operatorname{MT}(n,d,k)\le\operatorname{MD}(n,d,k)+O(d)$ for all $(d,k)$ and sufficiently large $n$, with an absolute constant in the $O(d)$ term.

\section*{AI statement}
The authors used ChatGPT 6 and 6.2 Sol to develop the proofs, in
particular with help implementing the heavy computational aspects
needed to apply the method developed in~\cite{CSZ26a} to
$d$-degenerate graphs and $d$-trees. The authors are responsible
for the content of this paper.
\section*{Acknowledgements}

We would like to thank Riste \v{S}krekovski for his helpful advice in the use of AI in early stages of this paper.

\end{document}